\documentclass[11pt]{amsart}

\usepackage[margin=1in]{geometry}
\usepackage{amsmath,amssymb,amsthm,mathtools}
\usepackage{tikz-cd}
\usepackage{booktabs}
\usepackage{enumitem}
\usepackage[colorlinks=true,linkcolor=blue,citecolor=blue,urlcolor=blue]{hyperref}

\newtheorem{theorem}{Theorem}[section]
\newtheorem{proposition}[theorem]{Proposition}
\newtheorem{lemma}[theorem]{Lemma}
\newtheorem{corollary}[theorem]{Corollary}
\newtheorem*{maintheorem}{Main Theorem}
\theoremstyle{definition}
\newtheorem{definition}[theorem]{Definition}
\newtheorem{example}[theorem]{Example}
\newtheorem{remark}[theorem]{Remark}

\newcommand{\CC}{\mathbb{C}}
\newcommand{\AAA}{\mathbb{A}}
\newcommand{\PP}{\mathbb{P}}
\newcommand{\ZZ}{\mathbb{Z}}
\newcommand{\OO}{\mathcal{O}}
\newcommand{\cU}{\mathcal{U}}
\newcommand{\cC}{\mathcal{C}}
\newcommand{\m}{\mathfrak{m}}
\DeclareMathOperator{\Pic}{Pic}
\DeclareMathOperator{\Alb}{Alb}
\DeclareMathOperator{\Hom}{Hom}
\DeclareMathOperator{\End}{End}
\DeclareMathOperator{\Ann}{Ann}
\DeclareMathOperator{\rk}{rk}
\DeclareMathOperator{\codim}{codim}
\DeclareMathOperator{\Spec}{Spec}
\DeclareMathOperator{\Unip}{Unip}
\title[ACM Bundles on Varieties of Maximal Albanese Dimension]{ACM bundles on varieties of Maximal Albanese Dimension}

\author{Edoardo Ballico}
\address{Dipartimento di Matematica, Università di Trento, Via Sommarive 14, 38123 Povo (TN), Italy}
\email{edoardo.ballico@unitn.it}

\author{Francesco Malaspina}
\address{Dipartimento di Scienze Matematiche, Politecnico di Torino, Corso Duca degli Abruzzi 24, 10129 Torino, Italy}
\email{francesco.malaspina@polito.it}

\author{Soham Mondal}
\address{Department of Mathematics, IISER Berhampur, Ganjam, Odisha-760003, India}
\email{getsoham1@gmail.com}
\begin{document}

\begin{abstract}
We study arithmetically Cohen-Macaulay (ACM) bundles on varieties of maximal Albanese dimension. We construct explicit wild families of indecomposable ACM bundles of arbitrary rank and different Chern classes. Furthermore, we analyze extensions between strongly ACM-admissible line bundles via cohomological support loci and construct  families of $\mu_H$-stable ACM bundles of every rank $r \ge 2$, whose dimensions grow linearly with $r$ (and hence become arbitrarily large), on product surfaces, product threefolds, and surfaces isogenous to a higher product.

\end{abstract}

\subjclass[2020]{Primary 14J60; Secondary 13C14, 14F05, 14K05, 14K30}
\keywords{ACM and Ulrich bundles, Varieties of maximal Albanese dimension}
\maketitle
\section{Introduction}

Let $X$ be a smooth projective variety of dimension $n$ and let $H$ be an ample line
bundle on $X$. A vector bundle $E$ on $X$ is called \emph{arithmetically
Cohen--Macaulay} (ACM) with respect to $H$ if
\begin{equation}\label{eq:ACM}
H^i\big(X,E\otimes H^{t}\big)=0\qquad\text{for all } t\in\ZZ \text{ and all } 0<i<n.
\end{equation}
When $H$ is very ample and embeds $X$ in a projectively normal way, this is the same as
asking that the graded module $\bigoplus_{t}H^0(X,E\otimes H^t)$ be a maximal
Cohen--Macaulay module over the section ring of $H$. ACM bundles measure how far $X$ is
from projective space. 

A few ACM varieties $X$ support only finitely many isomorphism classes of indecomposable
ACM sheaves (up to twist); in this case, $X$ is of finite CM representation type, or CM-finite.
These varieties are classified in \cite{EH88} and turn out to be projective spaces, smooth quadrics,
rational normal curves, the Veronese surface in $\PP^5$ and the rational surface scroll of degree 3
in $\PP^4$. All ACM subvarieties $X$ besides these cases are CM-infinite.

Some varieties support at most 1-dimensional families of isomorphism classes
of indecomposable ACM sheaves. In dimension 1, this happens when $X$ is an elliptic curve
(by \cite{Ati57}). In higher dimension, this happens when $X$ is a rational surface scroll of degree 4 in $\PP^5$; see \cite{FM}. A variety $X$ with this property is of tame CM-type.

Faenzi and Pons-Llopis showed that most ACM varieties are of \emph{wild} CM type~\cite{FPL}.
 A category of ACM bundles is of \emph{wild representation type} if it contains a family of objects equivalent to the category of finite-length modules over the free algebra in two variables. In particular, geometrically, there exist arbitrarily large-dimensional families of pairwise non-isomorphic indecomposable ACM bundles. Classifying such bundles is  hard and it is related to the famously unsolvable problem of classifying pairs of commuting matrices up to simultaneous conjugation (see \cite{ACMab} Appendix A).

On an abelian variety $A$ of dimension $g\ge2$, the structure sheaf is \emph{not} ACM,
because $H^i(A,\OO_A)\neq0$ for all $0\le i\le g$. The recent preprint~\cite{ACMab}
proves that every non-trivial $P\in\Pic^0(A)$ is ACM for every polarization, constructs
indecomposable ACM bundles of every rank, and shows that ACM bundles on $A$ are of wild
type.

In this paper we extend these results from abelian varieties to all
varieties of \emph{maximal Albanese dimension} (MAD), explicitly constructing wild families of ACM bundles.
We work over $k=\CC$. All varieties are smooth and projective. We write $n=\dim X\ge2$, $q=h^1(X,\OO_X)$, and
$a\colon X\to A=\Alb(X)$ for the Albanese map, so $\dim A=q$. We say $X$ has
\emph{maximal Albanese dimension} if $\dim a(X)=n$. In that case $q\ge n\ge 2$.
For a line bundle or divisor $D$ and a sheaf $F$ we write $F(D)=F\otimes\OO_X(D)$.

Our strategy is as follows. In Section 2, we establish the existence of continuous families of ACM line bundles on MAD  varieties  using generic vanishing theorems. In Section 3, we define unipotent bundles and pull them back along the Albanese map, twisting by our ACM line bundles to construct higher rank ACM bundles. Section 4 provides explicit flat families of unipotent bundles, calculating the exact dimension of the curvilinear locus. In Section 5, we show that by twisting these families with carefully chosen line bundles (which we call strongly ACM-admissible), we obtain wild families of ACM bundles with different first Chern classes.

In Section~6, we study extensions between strongly
ACM-admissible line bundles, and give sufficient
conditions for constructing slope-stable ACM bundles.
We apply these criteria to products of curves and
discuss the construction of Ulrich bundles and their
representation type on certain product varieties.

We summarize our main findings in the following theorem:

\begin{maintheorem}
Let $X$ be a smooth projective variety of maximal Albanese dimension of dimension $n \ge 2$, equipped with an ample line bundle $H$ such that $H-K_X$ is ample.
\begin{enumerate}
    \item $X$ supports continuous families of ACM line bundles of dimension $q = h^1(X, \OO_X)$.
    \item The category of ACM bundles on $X$ is of wild representation type. In particular, $X$ carries explicit families of indecomposable, pairwise non-isomorphic ACM bundles of every rank $r \ge 1$ of dimension $q+(r-1)(q-1)$.
    \item For every strongly ACM-admissible line bundle $M$ with respect to $H$ (which always exists once $H$ is sufficiently ample relative to $\omega_X$), there exist wild families of indecomposable ACM bundles of every rank $r \ge 1$ with first Chern class $c_1(F) = r c_1(M)$ and of dimension at least $q + (r-1)(q-1)$.

\item Whenever $(X,H)$ admits strongly ACM-admissible line bundles $M_1, M_2$ realizing the minimal positive $H$-degree jump $\delta$ with $\operatorname{Ext}^1_X(M_2 \otimes P_j, M_1 \otimes P_0) \neq 0$ for general $P_0, P_j \in \Pic^0(X)$, it carries $\mu_H$-stable ACM bundles of every rank $r \ge 2$; when in addition $\Hom_X(M_1 \otimes P_0, M_2 \otimes P_j) = 0$, these form continuous families whose dimensions grow linearly with $r$ (realized explicitly on product surfaces, product threefolds, and surfaces isogenous to a higher product).
\end{enumerate}
\end{maintheorem}

Recently, Coskun and Nuer \cite{Izz} proved that every integral
Cohen--Macaulay projective variety carries Ulrich bundles, and is
Ulrich-wild in dimension $\ge 2$, with respect to $mH$ for every ample
$H$ and all $m \gg 0$. Their result is much more general and gives the
stronger Ulrich property, but it needs a large multiple of $H$. Since
Ulrich bundles are ACM, it gives ACM bundles on our varieties only for
such multiples. In contrast, our results hold for a fixed $H$ (we only need $H-K_X$ ample), our bundles are explicit with known cohomology
(Proposition~\ref{prop:cohtable}), they exist in every rank $r\ge 1$,
and, under the hypotheses of part~(4), they include $\mu_H$-stable ones.
We also give an explicit example of Ulrich bundles for a fixed
polarization: on $C\times Y_1\times Y_2$, where $C$ has genus $4$ and
$Y_1,Y_2$ are elliptic curves, with $H=(11,19,6)$, we obtain simple
Ulrich bundles of every rank $r\ge 2$ (Remark~\ref{rem:ulrich-wildness}).

\section{ACM Line Bundles}

Fix an ample line bundle $H$ on $X$ and put
\[
\cU=\cU(X)=\big\{\,Q\in\Pic^0(A)\;:\;H^i(X,a^*Q)=0\ \text{ for all } 0\le i\le n-1\,\big\}.
\]

Our first result provides ACM line bundles.

\begin{lemma}\label{lem:rank1}
Let $X$ have maximal Albanese dimension and let $H$ be ample with $H-K_X$ ample. Then
$\cU$ is a non-empty Zariski open subset of $\Pic^0(A)$, and for every $Q\in\cU$ the line
bundle $a^*Q$ is ACM with respect to $H$. Distinct points of $\cU$ give non-isomorphic
line bundles, so we get a $q$-dimensional family of ACM line bundles.
\end{lemma}

We recall the generic vanishing theorem. For a smooth projective variety $X$ put
\[
S^i(X)=\{P\in\Pic^0(X)\;:\;H^i(X,P)\neq0\}.
\]

\begin{theorem}[Green--Lazarsfeld~\cite{GL}]\label{thm:GL}
$S^i(X)$ is Zariski closed and $\codim_{\Pic^0(X)}S^i(X)\ge\dim a(X)-i$ for all $i$.
\end{theorem}

\begin{lemma}\label{lem:U-open}
If $X$ has maximal Albanese dimension, then $\cU$ is a non-empty open subset of
$\Pic^0(A)$.
\end{lemma}

\begin{proof}
Pullback $a^*\colon\Pic^0(A)\to\Pic^0(X)$ is an isomorphism. This is the universal
property of the Albanese variety, together with the fact that $\Pic^0(X)$ is reduced in
characteristic zero. Under this isomorphism, $\cU$ is the complement of
$S^0(X)\cup\cdots\cup S^{n-1}(X)$. Since $\dim a(X)=n$, Theorem~\ref{thm:GL} gives
$\codim S^i(X)\ge n-i\ge1$ for $0\le i\le n-1$. So the finite union is a proper closed
subset of the irreducible variety $\Pic^0(X)$, and its complement is open and
non-empty.
\end{proof}

\begin{remark}
By Serre duality $H^i(X,P)\cong H^{n-i}(X,\omega_X\otimes P^{-1})^\vee$. So $\cU$ can
also be described with the loci
$V^j(\omega_X)=\{P:H^j(X,\omega_X\otimes P)\neq0\}$ for $1\le j\le n$:
$Q\in\cU$ if and only if $a^*Q^{-1}\notin V^1(\omega_X)\cup\cdots\cup V^n(\omega_X)$.
\end{remark}

\begin{proof}[Proof of Lemma~\ref{lem:rank1}]
Fix $Q\in\cU$, which is non-empty and open by Lemma~\ref{lem:U-open}. We check
\eqref{eq:ACM} for $E=a^*Q$ in three steps.

\emph{Step 1: $t=0$.} By the definition of $\cU$, $H^i(X,a^*Q)=0$ for $0\le i\le n-1$,
in particular for $0<i<n$.

\emph{Step 2: $t\ge1$.} Write
\[
a^*Q\otimes H^{t}=\omega_X\otimes M_t,\qquad
M_t=(H-K_X)+(t-1)H+a^*Q .
\]
Here $H-K_X$ is ample, $(t-1)H$ is nef, and $a^*Q$ is numerically trivial, so $M_t$ is
ample. Kodaira vanishing gives $H^i(X,a^*Q\otimes H^t)=0$ for all $i>0$.

\emph{Step 3: $t=-k$ with $k\ge1$.} By Serre duality,
\[
H^i\big(X,a^*Q\otimes H^{-k}\big)\cong
H^{n-i}\big(X,\omega_X\otimes a^*Q^{-1}\otimes H^{k}\big)^\vee .
\]
The line bundle $a^*Q^{-1}\otimes H^k$ is ample, so by Kodaira vanishing the right side
is zero when $n-i>0$, that is, when $i<n$. This step does not use the condition on $H$.

So $a^*Q$ is ACM. Since $a^*$ is injective on $\Pic^0$, distinct $Q$ give distinct line
bundles, and the family has dimension $\dim\cU=\dim\Pic^0(A)=q$.

If $X=A$, then $a=\mathrm{id}$ and $K_A=0$, so $H-K_A=H$ is ample for every ample $H$.
Moreover $H^i(A,P)=0$ for all $i$ when $P\in\Pic^0(A)$ is non-trivial~\cite[\S8]{Mum}, so
$\cU=\Pic^0(A)\setminus\{\OO_A\}$.
\end{proof}

\begin{remark}[On the condition on $H$]\label{rem:H}
If $L$ is any ample line bundle, then $L^m\otimes\omega_X^{-1}$ is ample for all $m\gg0$.
So $H=L^m$ satisfies the condition of Lemma~\ref{lem:rank1} for all $m\gg0$. The condition is used
only in Step~2.
\end{remark}

\section{Higher Rank ACM Bundles}

\begin{definition}
A vector bundle $U$ on an abelian variety $A$ is \emph{unipotent} if it has a filtration
by subbundles
\[
0=U_0\subset U_1\subset\cdots\subset U_r=U,\qquad U_j/U_{j-1}\cong\OO_A\quad(1\le j\le r).
\]
The same definition is used on any variety $X$, with $\OO_X$ in place of $\OO_A$.
\end{definition}

\begin{theorem}\label{thm:higher_rank}
Let $X$, $H$ and $\cU$ be as in Section 2. Let $U,U'$ be unipotent bundles on $A$ and
let $Q,Q'\in\cU$. Then:
\begin{enumerate}[label=(\arabic*)]
\item $E=a^*(U\otimes Q)$ is ACM with respect to $H$;
\item $E$ is indecomposable if and only if $U$ is indecomposable;
\item $a^*(U\otimes Q)\cong a^*(U'\otimes Q')$ if and only if $Q\cong Q'$ and $U\cong U'$;
\item $E$ is $\mu_H$-semistable of slope $0$, and it is not $\mu_H$-stable if $\rk U\ge2$.
\end{enumerate}
\end{theorem}

\begin{lemma}\label{lem:unip-closed}
Let $U,V$ be unipotent bundles on $A$ of ranks $r,s$. Then $U^\vee$ and
$U^\vee\otimes V$ are unipotent. If $f\colon Y\to A$ is any morphism, then $f^*U$ is
unipotent.
\end{lemma}

\begin{proof}
Let $0=U_0\subset\cdots\subset U_r=U$ be a unipotent filtration. Put
$F_k=(U/U_{r-k})^\vee\subset U^\vee$ for $0\le k\le r$. Then $F_0=0$, $F_r=U^\vee$, and
\[
F_k/F_{k-1}\cong\big(U_{r-k+1}/U_{r-k}\big)^\vee\cong\OO_A^\vee=\OO_A .
\]
So $U^\vee$ is unipotent. Next, let $0 = V_0 \subset \dots \subset V_s = V$ be a unipotent filtration of $V$.
Then the subbundles $U^\vee \otimes V_j$ filter $U^\vee \otimes V$ with quotients
$U^\vee \otimes (V_j/V_{j-1}) \cong U^\vee$.  Each quotient
is unipotent, and an extension of unipotent bundles is unipotent (join the two
filtrations). Finally, $f^*$ is exact on vector bundles and $f^*\OO_A=\OO_Y$, so $f^*$
sends a unipotent filtration to a unipotent filtration.
\end{proof}

\begin{lemma}\label{lem:H0H1}
Let $X$ be any smooth projective variety with Albanese map $a\colon X\to A$. For every
unipotent bundle $W$ on $A$:
\begin{enumerate}[label=(\alph*)]
\item $H^0(a^*)\colon H^0(A,W)\to H^0(X,a^*W)$ is an isomorphism;
\item $H^1(a^*)\colon H^1(A,W)\to H^1(X,a^*W)$ is injective.
\end{enumerate}
\end{lemma}

\begin{proof}
We use induction on $r=\rk W$.

\emph{Case $r=1$, so $W=\OO_A$.} Both $H^0$ groups are $k$, and the map is the identity
on constants. The map $H^1(A,\OO_A)\to H^1(X,\OO_X)$ is the differential at the origin
of $a^*\colon\Pic^0(A)\to\Pic^0(X)$. Since $a^*$ is an isomorphism, this map is an
isomorphism.

\emph{Induction step.} Let $r\ge2$ and choose an exact sequence
$0\to W_1\to W\to\OO_A\to0$ with $W_1$ unipotent of rank $r-1$. Pulling back gives
$0\to a^*W_1\to a^*W\to\OO_X\to0$. The long exact sequences of cohomology fit into a
commutative diagram:
\[
\begin{tikzcd}[column sep=small, font=\small]
0\arrow[r] & H^0(W_1)\arrow[r]\arrow[d,"\alpha_1"] & H^0(W)\arrow[r]\arrow[d,"\alpha_2"] &
H^0(\OO_A)\arrow[r]\arrow[d,"\alpha_3"] & H^1(W_1)\arrow[r]\arrow[d,"\alpha_4"] &
H^1(W)\arrow[r]\arrow[d,"\alpha_5"] & H^1(\OO_A)\arrow[d,"\alpha_6"]\\
0\arrow[r] & H^0(a^*W_1)\arrow[r] & H^0(a^*W)\arrow[r] &
H^0(\OO_X)\arrow[r] & H^1(a^*W_1)\arrow[r] &
H^1(a^*W)\arrow[r] & H^1(\OO_X)
\end{tikzcd}
\]
By induction $\alpha_1$ is an isomorphism and $\alpha_4$ is injective. By the case
$r=1$, $\alpha_3$ and $\alpha_6$ are isomorphisms.

(a) Apply the four lemma to the first four columns: $\alpha_1,\alpha_3$ are surjective
and $\alpha_4$ is injective, so $\alpha_2$ is surjective. Also $\alpha_1,\alpha_3$ are
injective, so $\alpha_2$ is injective (the left zero gives the needed injectivity at the
start).

(b) Apply the four lemma to the columns $\alpha_3,\alpha_4,\alpha_5,\alpha_6$:
$\alpha_3$ is surjective and $\alpha_4,\alpha_6$ are injective, so $\alpha_5$ is
injective.
\end{proof}

\begin{corollary}[Full faithfulness]\label{cor:ff}
For unipotent bundles $U,V$ on $A$, pull-back gives an isomorphism
\[
\Hom_A(U,V)\xrightarrow{\ \sim\ }\Hom_X(a^*U,a^*V).
\]
\end{corollary}

\begin{proof}
We have $\Hom_A(U,V)=H^0(A,U^\vee\otimes V)$ and
$\Hom_X(a^*U,a^*V)=H^0(X,a^*(U^\vee\otimes V))$. The bundle $W=U^\vee\otimes V$ is
unipotent by Lemma~\ref{lem:unip-closed}. Now apply Lemma~\ref{lem:H0H1}(a).
\end{proof}

\begin{lemma}\label{lem:H0P}
Let $P\in\Pic^0(X)$ be non-trivial and let $W$ be a unipotent bundle on $X$. Then
$H^0(X,W\otimes P)=0$.
\end{lemma}

\begin{proof}
For $W=\OO_X$: a non-zero section of $P$ would give an effective divisor that is
numerically trivial, hence zero, so $P\cong\OO_X$, which is a contradiction. In general,
use induction on the rank with $0\to W_1\otimes P\to W\otimes P\to P\to0$ and the left
exactness of $H^0$.
\end{proof}

\begin{proof}[Proof of Theorem~\ref{thm:higher_rank}]
Let $0=U_0\subset\cdots\subset U_r=U$ be a unipotent filtration and put
$E_j=a^*(U_j\otimes Q)$.

(1) We have exact sequences $0\to E_{j-1}\to E_j\to a^*Q\to0$. Twist by $H^t$ and take
cohomology:
\[
H^i\big(E_{j-1}\otimes H^t\big)\longrightarrow H^i\big(E_j\otimes H^t\big)\longrightarrow
H^i\big(a^*Q\otimes H^t\big).
\]
For $0<i<n$ the right group is zero by Lemma~\ref{lem:rank1}, and the left group is zero by induction
on $j$ (the case $j=1$ is Lemma~\ref{lem:rank1}). So the middle group is zero, and $E=E_r$ is ACM.

(2) We have
\[
\End_X(E)=H^0\big(X,a^*(U^\vee\otimes U)\otimes a^*Q^{-1}\otimes a^*Q\big)
=H^0\big(X,a^*(U^\vee\otimes U)\big)\cong\End_A(U)
\]
by Corollary~\ref{cor:ff}. By Atiyah's Krull--Schmidt theorem~\cite{At}, a vector
bundle on a complete variety is indecomposable if and only if its endomorphism ring is
local. So $E$ is indecomposable if and only if $U$ is.

(3) The implication ``$\Leftarrow$'' is clear. Suppose
$\phi\colon a^*(U\otimes Q)\xrightarrow{\sim}a^*(U'\otimes Q')$. If $Q\neq Q'$, then
$P=a^*(Q'\otimes Q^{-1})$ is non-trivial because $a^*$ is injective on $\Pic^0$, and
\[
\Hom_X\big(a^*(U\otimes Q),a^*(U'\otimes Q')\big)=H^0\big(X,a^*(U^\vee\otimes U')\otimes P\big)=0
\]
by Lemmas~\ref{lem:unip-closed} and~\ref{lem:H0P}. This contradicts $\phi\neq0$. So
$Q=Q'$. Then $\phi$ and $\phi^{-1}$ are elements of $\Hom_X(a^*U,a^*U')$ and
$\Hom_X(a^*U',a^*U)$, and by Corollary~\ref{cor:ff} they come from mutually inverse maps
$U\rightleftarrows U'$. So $U\cong U'$.

(4) $E$ is an iterated extension of the line bundle $a^*Q$, which is numerically trivial
and hence $\mu_H$-stable of slope $0$. An extension of semistable sheaves of the same
slope is semistable of that slope. If $r\ge2$, the subbundle $E_1=a^*Q$ has slope $0$
and rank $1<r$, so $E$ is not stable.
\end{proof}

\begin{proposition}[Cohomology table]\label{prop:cohtable}
Let $E=a^*(U\otimes Q)$ be as in Theorem~\ref{thm:higher_rank}, with $\operatorname{rk}U=r$, and put $\chi_t=\chi(X,H^t)$. Then for every $t\in\mathbb{Z}$ at most one cohomology group of $E\otimes H^t$ is non-zero, as follows:
\begin{center}
\begin{tabular}{lll}
\hline
twist & only possibly non-zero cohomology & dimension\\
\hline
$t\ge1$ & $H^0(X,E\otimes H^t)$ & $r\,\chi_t$\\
$t=0$ & $H^n(X,E)$ & $r\,(-1)^n\chi(\mathcal{O}_X)$\\
$t\le-1$ & $H^n(X,E\otimes H^t)$ & $r\,(-1)^n\chi_t$\\
\hline
\end{tabular}
\end{center}
In particular $(-1)^n\chi(\mathcal{O}_X)\ge0$, and if $X=A$ then $H^i(A,E)=0$ for all $i$.
\end{proposition}

\begin{proof}
For $t\ge1$, Step~2 of the proof of Lemma~\ref{lem:rank1} shows that $a^*Q\otimes H^t$ has no higher cohomology. For $t\le-1$, Step~3 shows that $H^i(X,a^*Q\otimes H^t)=0$ for all $i<n$. For $t=0$ the same holds by the definition of $\mathcal{U}$. Since $E\otimes H^t$ is an iterated extension of copies of $a^*Q\otimes H^t$ (see the proof of Theorem~\ref{thm:higher_rank}), the same vanishing holds for $E\otimes H^t$. As $a^*Q$ is numerically trivial, Riemann--Roch gives $\chi(a^*Q\otimes H^t)=\chi_t$, hence $\chi(E\otimes H^t)=r\,\chi_t$ by additivity. Since at most one cohomology group of $E\otimes H^t$ is non-zero, its dimension is $\pm r\,\chi_t$, which gives the table. In particular $r\,(-1)^n\chi(\mathcal{O}_X)=h^n(X,E)\ge0$. Finally, if $X=A$ then $\chi(\mathcal{O}_A)=0$, so all cohomology of $E$ vanishes.
\end{proof}

\begin{remark}\label{rem:cohtable}
We record three consequences of Proposition~\ref{prop:cohtable}.
\begin{enumerate}
\item \emph{Initialization.} We have $H^0(X,E)=0$ and $h^0(X,E\otimes H)=r\,\chi_1=r\,h^0(X,H)$, where the last equality holds because $H-K_X$ is ample, so $H^i(X,H)=0$ for $i>0$. Hence, if $h^0(X,H)\neq0$ (for instance if $H$ is very ample), the twist $E(H)$ is an initialized ACM bundle. This is used in Remark~\ref{rem:comparison}.
\item \emph{Hilbert function.} If $H$ is very ample and the embedding it defines is projectively normal, the maximal Cohen--Macaulay module $\Gamma_*(E)=\bigoplus_{t}H^0(X,E\otimes H^t)$ satisfies $\dim_k\Gamma_*(E)_t=r\,h^0(X,H^t)$ for $t\ge1$ and $\Gamma_*(E)_t=0$ for $t\le0$. Thus $\Gamma_*(E)$ has rank $r$ and multiplicity $r\,H^n$ over the section ring of $H$.
\item \emph{A known inequality.} By Serre duality, $(-1)^n\chi(\mathcal{O}_X)=\chi(\omega_X)$, so the inequality $(-1)^n\chi(\mathcal{O}_X)\ge0$ recovers the known fact that $\chi(\omega_X)\ge0$ on varieties of maximal Albanese dimension, a consequence of generic vanishing \cite{GL}.
\end{enumerate}
\end{remark}

\begin{corollary}[Wild type]\label{cor:wild}
Fix $Q\in\cU$. The functor $U\mapsto a^*(U\otimes Q)$ is a fully faithful exact functor
from unipotent bundles on $A$ to ACM bundles on $(X,H)$. 
By Mukai's equivalence \cite{ Mu81}, the category of unipotent bundles on the abelian variety $A$ is equivalent to the category of finite-length modules over the completed local ring $\widehat{\mathcal{O}}_{\widehat{A},0} \cong k[[x_1,\dots,x_q]]$.
Composing these functors, the category of ACM bundles on $(X,H)$
contains a full exact subcategory equivalent to the category of finite-length modules
over $k[[x_1,\dots,x_q]]$. Since $q\ge2$, this category contains pairs of commuting
nilpotent matrices of every size, so it is of wild representation type~\cite{GP,Drozd}. In particular, $X$
carries families of indecomposable, pairwise non-isomorphic ACM bundles of every rank
$r$, of dimension at least $q+(r-1)(q-1)$, which tends to infinity with $r$.
\end{corollary}

\begin{proof}
Exactness holds because $a^*$ is exact on vector bundles and $-\otimes Q$ is exact.
Full faithfulness follows from Corollary~\ref{cor:ff}, because
$\Hom(U\otimes Q,V\otimes Q)=\Hom(U,V)$. The image consists of ACM bundles by
Theorem~\ref{thm:higher_rank}(1). The dimension statement is Theorem~\ref{thm:explicit}.
\end{proof}

\section{Explicit Families of Unipotent Bundles}

\begin{theorem}\label{thm:explicit}
Let $R_g=k[[x_1,\dots,x_g]]$ with $g\ge2$, and let $r\ge1$. There is an explicit flat
family $\{M_s\}_{s\in\AAA^{(r-1)(g-1)}}$ of indecomposable $R_g$-modules of length $r$,
with $M_s\not\cong M_{s'}$ for $s\neq s'$. A module $M$ of length $r$ is isomorphic to
some $M_s$ if and only if $x_1^{r-1}M\neq0$. The curvilinear locus (the modules
isomorphic to $k[t]/(t^r)$) has dimension exactly $(r-1)(g-1)$. Taking $g=q$ and
applying Theorem~\ref{thm:higher_rank}, $X$ carries a family of pairwise non-isomorphic indecomposable ACM
bundles of rank $r$ of dimension $q+(r-1)(q-1)$.
\end{theorem}

\subsection{From bundles to modules}
Let $\widehat A=\Pic^0(A)$ and $R_g=\widehat{\OO}_{\widehat A,0}\cong k[[x_1,\dots,x_g]]$,
where $g=\dim A$.

\begin{theorem}[Mukai~\cite{Mu81}]\label{thm:Mukai}
The Fourier--Mukai transform gives an equivalence of abelian categories
\[
\Unip(A)\simeq\{\text{finite-length }R_g\text{-modules}\},
\]
under which the rank of a unipotent bundle equals the length of the module.
\end{theorem}

Since the equivalence keeps isomorphism classes, endomorphism rings and direct sums, it
suffices to construct modules.

\begin{remark}[Families]\label{rem:families}
If $B$ is a $k$-algebra and $\mathcal M$ is an $R_g\otimes_k B$-module that is free of
rank $r$ over $B$ and on which $x_1,\dots,x_g$ act nilpotently, then the relative
Fourier--Mukai transform gives a vector bundle on $A\times\Spec B$ whose fibers are the
unipotent bundles of the fibers of $\mathcal M$. Pulling back by $a\times\mathrm{id}$
and twisting by $Q$ gives a family of ACM bundles on $X$.
\end{remark}

\begin{lemma}\label{lem:cyclic}
Let $R$ be a commutative local ring and $I\subset R$ an ideal. Then
$\End_R(R/I)\cong R/I$. In particular $R/I$ is indecomposable, and $\Ann_R(R/I)=I$.
\end{lemma}

\begin{proof}
Define $\psi\colon R/I\to\End_R(R/I)$ by $\psi(\bar a)(\bar b)=\overline{ab}$. If
$\eta\in\End_R(R/I)$, put $\bar m=\eta(\bar1)$. Then
$\eta(\bar c)=c\,\eta(\bar1)=\overline{cm}=\psi(\bar m)(\bar c)$, so $\psi$ is onto. If
$\psi(\bar a)=0$, then $\bar a=\psi(\bar a)(\bar1)=0$, so $\psi$ is one-to-one. The ring
$R/I$ is a quotient of a local ring, hence local (or zero), so $R/I$ is indecomposable.
The statement $\Ann_R(R/I)=I$ is clear.
\end{proof}

\subsection{The curvilinear family}
Fix $g\ge2$ and $r\ge1$, and let $N=(r-1)(g-1)$. For a point
$s=(a_{ij})_{2\le i\le g,\;1\le j\le r-1}\in\AAA^{N}$ put
\[
f_i(t)=\sum_{j=1}^{r-1}a_{ij}t^j\quad(2\le i\le g),\qquad
I_s=\big(x_1^r,\;x_2-f_2(x_1),\;\dots,\;x_g-f_g(x_1)\big),\qquad
M_s=R_g/I_s .
\]
Note that $f_i(0)=0$. This makes every $x_i$ act nilpotently, so $M_s$ is supported at
the origin.

\begin{proposition}\label{prop:Ms}
For every $s\in\AAA^N$:
\begin{enumerate}[label=(\alph*)]
\item the map $\pi_s\colon R_g\to k[t]/(t^r)$, $x_1\mapsto t$, $x_i\mapsto f_i(t)$, is
onto with kernel $I_s$, so $M_s\cong k[t]/(t^r)$ has length $r$, with $k$-basis
$1,x_1,\dots,x_1^{r-1}$;
\item $M_s$ is indecomposable, and $\End_{R_g}(M_s)\cong k[t]/(t^r)$;
\item $M_s\cong M_{s'}$ if and only if $s=s'$.
\end{enumerate}
\end{proposition}

\begin{proof}
(a) The map $\pi_s$ is well defined because $t$ and $f_i(t)$ are nilpotent in
$k[t]/(t^r)$, and it is onto because $t$ is in the image. Clearly $I_s\subseteq\ker\pi_s$.
Modulo $I_s$, every $x_i$ with $i\ge2$ can be replaced by $f_i(x_1)$, so $R_g/I_s$ is
spanned by $1,x_1,\dots,x_1^{r-1}$ and has dimension at most $r$. Since
$\dim_k k[t]/(t^r)=r$, the induced surjection $R_g/I_s\to k[t]/(t^r)$ is an isomorphism.

(b) This follows from (a) and Lemma~\ref{lem:cyclic}.

(c) Suppose $M_s\cong M_{s'}$. Isomorphic modules have the same annihilator, so
$I_s=I_{s'}$ by Lemma~\ref{lem:cyclic}. For $2\le i\le g$ we have
$x_i-f_{i,s}(x_1)\in I_s$ and $x_i-f_{i,s'}(x_1)\in I_{s'}=I_s$, so
$h_i(x_1)=f_{i,s'}(x_1)-f_{i,s}(x_1)\in I_s=\ker\pi_s$. This means $h_i(t)=0$ in
$k[t]/(t^r)$, that is, $t^r$ divides $h_i(t)$. But $\deg h_i\le r-1$, so $h_i=0$, and
the coefficients agree: $a_{ij}=a'_{ij}$ for all $i,j$. So $s=s'$.
\end{proof}

\begin{remark}[The family over a base]
Let $B_r=k[a_{ij}]$ be the polynomial ring in the $N$ variables, and let
$\mathcal M_r=B_r[t]/(t^r)$, with $x_1$ acting by $t$ and $x_i$ by
$f_i(t)=\sum_j a_{ij}t^j$. Then $\mathcal M_r$ is free of rank $r$ over $B_r$, and its
fiber at $s\in\Spec B_r=\AAA^N$ is $M_s$. By Remark~\ref{rem:families} this gives a
family of unipotent bundles of rank $r$ over $\AAA^N$.
\end{remark}

\subsection{The family is exactly a locus, and its dimension is exact}

\begin{theorem}\label{thm:exact}
Let $M$ be an $R_g$-module of length $r$. Then $M\cong M_s$ for some $s\in\AAA^N$ if and
only if $x_1^{r-1}M\neq0$. In that case $s$ is unique.
\end{theorem}

\begin{proof}
If $M=M_s$, then $x_1^{r-1}\cdot\bar1=\overline{x_1^{r-1}}\neq0$ by
Proposition~\ref{prop:Ms}(a).

Conversely, let $X_i$ be the $k$-linear map of multiplication by $x_i$ on $M$. These
are commuting nilpotent operators on the $r$-dimensional space $M$, since $M$ has finite
length. Since $X_1^{r-1}\neq0$ and $X_1^r=0$, the operator $X_1$ has one Jordan block
of size $r$. Choose $v\in M$ with $X_1^{r-1}v\neq0$. Then $v,X_1v,\dots,X_1^{r-1}v$ is
a basis of $M$.

Any operator $Y$ that commutes with $X_1$ is a polynomial in $X_1$: write
$Yv=\sum_{j=0}^{r-1}c_jX_1^jv$ and put $p(t)=\sum_jc_jt^j$. Then $Y$ and $p(X_1)$ agree
on $v$, so they agree on every $X_1^jv$, because both commute with $X_1$. So
$X_i=p_i(X_1)$ with $\deg p_i\le r-1$. Since $X_i$ is nilpotent and $p_i(X_1)$ has the
single eigenvalue $p_i(0)$, we get $p_i(0)=0$. Put $a_{ij}=$ the coefficient of $t^j$ in
$p_i$, and let $s=(a_{ij})$.

The map $R_g\to M$, $c\mapsto cv$, is onto (its image contains the basis), and its
kernel contains $x_1^r$ and $x_i-f_i(x_1)$, that is, it contains $I_s$. By length, it
induces an isomorphism $M_s\cong M$. Uniqueness follows from
Proposition~\ref{prop:Ms}(c).
\end{proof}

\begin{corollary}[Exact dimension of the curvilinear locus]\label{cor:curv}
Call a finite-length $R_g$-module \emph{curvilinear} if it is isomorphic to
$k[t]/(t^r)$ for some $r$. The isomorphism classes of curvilinear modules of length $r$
are covered by $g$ charts $\cC_r^{(1)},\dots,\cC_r^{(g)}$, each in bijection with
$\AAA^{(r-1)(g-1)}$. Here $\cC_r^{(1)}=\{M_s\}$, and $\cC_r^{(j)}$ is defined in the
same way with $x_j$ in place of $x_1$. In particular, the curvilinear locus has
dimension exactly $(r-1)(g-1)$, and the family $\{M_s\}$ is a dense open part of it.
\end{corollary}

\begin{proof}
Let $M\cong k[t]/(t^r)$ be curvilinear, and let $\tau_i(t)$ be the polynomial by which
$x_i$ acts, with $\tau_i(0)=0$. The maximal ideal $\m$ maps onto $(t)/(t^r)$, so the
images of $x_1,\dots,x_g$ span $(t)/(t^2)$. Hence some $\tau_j$ has a non-zero linear
term. Then $x_j^{r-1}M\neq0$, and Theorem~\ref{thm:exact} (with $x_j$ in place of $x_1$)
places $M$ in $\cC_r^{(j)}$. Each chart is in bijection with $\AAA^{(r-1)(g-1)}$ by
Theorem~\ref{thm:exact}. The condition $x_1^{r-1}M\neq0$ is open, so $\cC_r^{(1)}$ is
open, and it meets every other chart (for example, at the module where all $x_i$ act by
$t$).
\end{proof}

\begin{proof}[Proof of Theorem~\ref{thm:explicit}]
Combine Proposition~\ref{prop:Ms}, Theorem~\ref{thm:exact} and
Corollary~\ref{cor:curv}. Let $U_s$ be the unipotent bundle of rank $r$ corresponding to
$M_s$ under Theorem~\ref{thm:Mukai}. By Theorem~\ref{thm:higher_rank}(2),(3), the bundles
\[
E_{s,Q}=a^*(U_s\otimes Q),\qquad (s,Q)\in\AAA^{(r-1)(q-1)}\times\cU,
\]
are indecomposable ACM bundles of rank $r$ on $X$, pairwise non-isomorphic. The
parameter space has dimension $(r-1)(q-1)+q$.
\end{proof}

\section{Wild families with positive Chern classes}

The ACM bundles $E = a^*(U \otimes Q)$ constructed in Theorem~\ref{thm:higher_rank} are numerically flat: their first Chern class is zero in $\mathrm{Num}(X)$. We can use line bundles with specific positivity properties to transport this wildness into different degrees. 

\begin{definition}\label{def:admissible}
An ample line bundle $M$ is \emph{strongly ACM-admissible} with respect to $H$ if
\[
M \otimes \omega_X^{-1} \qquad \text{and} \qquad M^{-1} \otimes H 
\]
are ample line bundles.
\end{definition}

Such line bundles naturally exist whenever $H$ is sufficiently ample compared to $\omega_X$ and one considers intermediate ample bundles deep inside the ample cone.

\begin{remark}
Every strongly ACM-admissible line bundle $M$ is ACM
with respect to $H$. For the proof see the following Theorem.

\end{remark}

\begin{theorem}\label{thm:positive_chern}
Let $X$, $H$, and $a \colon X \to A$ be as above with $q := \dim A = h^1(X, \mathcal{O}_X) \ge 2$, and let $M$ be a strongly ACM-admissible line bundle with respect to $H$. For any unipotent bundle $U$ of rank $r \ge 1$ on $A$ and any $Q \in \operatorname{Pic}^0(A)$, the bundle $F = a^*(U \otimes Q) \otimes M$ is ACM with respect to $H$, satisfies $c_1(F) = r c_1(M)$, and is indecomposable if and only if $U$ is. Moreover, any family $\mathcal{M}_U$ of pairwise non-isomorphic indecomposable unipotent bundles of rank $r$ on $A$ yields a family of pairwise non-isomorphic indecomposable ACM bundles on $X$ of dimension $q + \dim \mathcal{M}_U$ (in particular, of dimension at least $q + (r-1)(q-1)$ for every $r \ge 1$).
\end{theorem}

\begin{proof}[Proof of Theorem~\ref{thm:positive_chern}]
Let $M$ be a strongly ACM-admissible line bundle with respect to $H$. Let $U$ be a unipotent bundle of rank $r$ on $A$, and $Q \in \operatorname{Pic}^0(A)$. Put $E = a^*(U \otimes Q)$ and define $F = E \otimes M$.

Let $0=U_0\subset\cdots\subset U_r=U$ be a unipotent filtration. By pulling back and twisting, $F$ inherits a filtration $0=F_0\subset\cdots\subset F_r=F$ whose successive quotients are exactly
\[
F_j/F_{j-1} \cong a^*Q \otimes M.
\]
To prove that $F$ is ACM with respect to $H$, it is enough by the long exact sequence of cohomology to show that the line bundle $L = a^*Q \otimes M$ is ACM with respect to $H$. We check condition \eqref{eq:ACM} for $L$ by considering the twists $L \otimes H^t = a^*Q \otimes M \otimes H^t$:

\emph{Case $t \ge 0$:} We rewrite the twisted bundle to isolate the canonical bundle:
\[
L \otimes H^t = \omega_X \otimes \big( (M \otimes \omega_X^{-1}) \otimes H^t \otimes a^*Q \big).
\]
By Definition~\ref{def:admissible}, $M \otimes \omega_X^{-1}$ is ample. Since $H^t$ is nef and $a^*Q$ is numerically trivial, the tensor product inside the parenthesis is strictly ample. By the Kodaira vanishing theorem, $H^i(X, L \otimes H^t) = 0$ for all $i > 0$.

\emph{Case $t \le -1$:} Write $t = -k$ with $k \ge 1$. By Serre duality, we have
\[
H^i\big(X, L \otimes H^{-k}\big) \cong H^{n-i}\big(X, \omega_X \otimes L^{-1} \otimes H^k\big)^\vee.
\]

We expand the bundle on the right-hand side as:
\[
\omega_X \otimes (a^*Q^{-1} \otimes M^{-1}) \otimes H^k = \omega_X \otimes \big( (M^{-1} \otimes H) \otimes H^{k-1} \otimes a^*Q^{-1} \big).
\]
By Definition~\ref{def:admissible}, $M^{-1} \otimes H$ is ample. Because $k \ge 1$, the bundle $H^{k-1}$ is nef. Since $a^*Q^{-1}$ is numerically trivial, the term in parentheses is ample. Applying the Kodaira vanishing theorem again yields $H^{n-i} = 0$ for $n-i > 0$, meaning $H^i(X, L \otimes H^{-k}) = 0$ for all $i < n$.

Therefore, the quotient $L$ is ACM, forcing the extension $F$ to be ACM. Finally, the first Chern class of $F$ is
\[
c_1(F) = c_1(E \otimes M) = c_1(E) + r c_1(M) = r c_1(M).
\]

To verify uniqueness and indecomposability, let $F_i = a^*(U_i \otimes Q_i) \otimes M$ ($i = 1, 2$) be two such bundles, so that
\[
\operatorname{Hom}_X(F_1, F_2) \cong H^0\big(X, a^*(U_1^\vee \otimes U_2 \otimes Q_1^{-1} \otimes Q_2)\big).
\]
If $Q_1 \neq Q_2$, then $a^*(Q_1^{-1} \otimes Q_2) \in \operatorname{Pic}^0(X) \setminus \{\mathcal{O}_X\}$ has $H^0 = 0$; since $U_1^\vee \otimes U_2$ is unipotent, induction on the rank shows that $\operatorname{Hom}_X(F_1, F_2) = 0$. Hence $F_1 \cong F_2$ forces $Q_1 \cong Q_2$. Moreover by Corollary \ref{cor:ff} $(U, Q)$ is uniquely determined up to isomorphism by $F$, and $F$ is indecomposable if and only if $U$ is.

Since $\dim \operatorname{Pic}^0(A) = q$, by Corollary \ref{cor:curv} our family has dimension at least $q + (r-1)(q-1)$ for every $r \ge 1$.
\end{proof}
\begin{remark}[Wildness and stability in positive degrees]\label{rem:positive_wild_stable}
The wildness behavior of ACM bundles in degree zero propagates and enriches when moving to positive degrees.

First, combining Theorem~\ref{thm:positive_chern} with Corollary~\ref{cor:wild}, fixing a strongly ACM-admissible line bundle $M$ yields a full exact subcategory of ACM bundles given by objects of the form $a^*(U \otimes Q) \otimes M$. Since tensoring by a line bundle is an equivalence of categories that preserves representation type, this immediately shows that the category of ACM bundles with highly positive Chern classes is of wild representation type on any variety of maximal Albanese dimension. However, like their degree-zero counterparts, the bundles obtained via this tensor product construction remain strictly semistable for rank $r \ge 2$.
\end{remark}

\begin{remark}\label{rem:ext1}
Let $V$ be a vector bundle of rank $r$ on $X$. The composite $\mathcal{O}_X\hookrightarrow\mathcal{E}nd(V)\xrightarrow{\operatorname{tr}}\mathcal{O}_X$ is multiplication by $r$, which is invertible since we work over $\mathbb{C}$. Hence the trace splits the inclusion, and
\[
\mathcal{E}nd(V)\cong\mathcal{O}_X\oplus\mathcal{E}nd_0(V),\qquad
\operatorname{Ext}^1_X(V,V)\cong H^1(X,\mathcal{O}_X)\oplus H^1\bigl(X,\mathcal{E}nd_0(V)\bigr),
\]
where $\mathcal{E}nd_0(V)$ denotes the trace-free endomorphisms. In particular $\operatorname{ext}^1_X(V,V)\ge q$.

The summand $H^1(X,\mathcal{O}_X)$ is the tangent space to $\operatorname{Pic}^0(X)$ at the origin, and corresponds to the deformations $V\otimes P$, $P\in\operatorname{Pic}^0(X)$. These twists form a genuinely $q$-dimensional family: if $V\otimes P\cong V$, then taking determinants gives $\det V\otimes P^{\otimes r}\cong\det V$, so $P^{\otimes r}\cong\mathcal{O}_X$. Since $\operatorname{Pic}^0(X)$ has only finitely many $r$-torsion points, each isomorphism class occurs only finitely often among the $V\otimes P$. For the $\mu_H$-stable bundles $E$ of Theorem~\ref{thm:general-extensions}(2), the twists $E\otimes P$ are again of the form \eqref{eq:gen-stable-ext}, with $P_0,\dots,P_{r-1}$ replaced by $P_0\otimes P,\dots,P_{r-1}\otimes P$. They therefore account for $q$ of the parameters in the dimension counts of Examples~\ref{23} and~\ref{ex:sihp_acm}.
\end{remark}

\section{Extensions of strongly ACM-admissible bundles, support loci, and stable wild families}

The indecomposable ACM bundles $F = a^*(U \otimes Q) \otimes M$ constructed in Theorem~\ref{thm:positive_chern} have first Chern class $c_1(F) = r c_1(M)$, but remain strictly $\mu_H$-semistable for all ranks $r \ge 2$ (Remark~\ref{rem:positive_wild_stable}). In this section, we study extensions between strongly ACM-admissible line bundles $M_1$ and $M_2$ (which are automatically ACM with respect to $H$ by Theorem~\ref{thm:positive_chern}, so any extension of direct sums of their $\operatorname{Pic}^0(X)$-twists remains ACM). We formulate a general criterion for wildness and $\mu_H$-stability via such extensions, and illustrate it explicitly on products of curves in dimensions two and three and on a surface isogenous to a higher product.

Notice that the hypotheses of the following theorem are completely natural in our setting. By Definition~\ref{def:admissible}, strongly ACM-admissible line bundles lie in a bounded open chamber of the N\'eron--Severi space determined by $\omega_X$ and $H$. Consequently, whenever $\rho(X) \ge 2$ or $q(X) > 0$, one can either deform a single bundle $M$ via topologically trivial twists $P \in \operatorname{Pic}^0(X) \setminus \{\mathcal{O}_X\}$ (yielding $\operatorname{Hom}_X(M, M \otimes P) = H^0(X, P) = 0$) or choose two distinct classes $M_1, M_2$ inside this chamber that are mutually orthogonal ($\operatorname{Hom}_X(M_1, M_2) = \operatorname{Hom}_X(M_2, M_1) = 0$) while leaving the intermediate cohomology $\operatorname{Ext}^1_X(M_2, M_1) \cong H^1(X, M_2^{-1} \otimes M_1)$ non-zero.

\begin{theorem}[General criterion for wild and $\mu_H$-stable ACM extensions]\label{thm:general-extensions}
Let $(X, H)$ be a smooth polarized projective variety of dimension $n \ge 2$, and let $M_1, M_2$ be strongly ACM-admissible line bundles with respect to $H$.
\begin{enumerate}
    \item[(1)] \emph{(Wildness via Kronecker quivers)} Assume that
    \[
        \operatorname{Hom}_X(M_1, M_2) = \operatorname{Hom}_X(M_2, M_1) = 0
        \quad \text{and} \quad
        c := \dim_k \operatorname{Ext}^1_X(M_2, M_1) \ge 3.
    \]
    Then the category $\operatorname{ACM}(X, H)$ is of wild representation type.
    \item[(2)] \emph{($\mu_H$-stable ACM bundles)} Let $\delta > 0$ be the minimum positive degree attained by the intersection product with $H^{n-1}$ on $\operatorname{Pic}(X)$, and assume that $\deg_H(M_2) - \deg_H(M_1) = \delta$. Then for every $r \ge 2$, any $P_0 \in \operatorname{Pic}^0(X)$, any pairwise distinct $P_1, \dots, P_{r-1} \in \operatorname{Pic}^0(X)$, and any extension
    \begin{equation}\label{eq:gen-stable-ext}
        0 \longrightarrow M_1 \otimes P_0 \longrightarrow E \longrightarrow \bigoplus_{j=1}^{r-1} (M_2 \otimes P_j) \longrightarrow 0
    \end{equation}
    whose extension components $e_j \in \operatorname{Ext}^1_X(M_2 \otimes P_j, M_1 \otimes P_0)$ are all non-zero, $E$ is a $\mu_H$-stable (hence simple and indecomposable) ACM bundle of rank $r$.
\end{enumerate}
\end{theorem}
\begin{proof}
By Theorem~\ref{thm:positive_chern}, strongly ACM-admissible line bundles are ACM with respect to $H$, hence any extension of direct sums of twists of $M_2$ by twists of $M_1$ is an ACM vector bundle.

(1) Since $M_1$ and $M_2$ are line bundles, $\operatorname{End}_X(M_1) \cong \operatorname{End}_X(M_2) \cong k$. Together with the orthogonality condition and $c = \dim_k \operatorname{Ext}^1_X(M_2, M_1) \ge 3$, it follows directly from \cite[Corollary~3.1]{FPL} (see also \cite{Drozd}) that the extension functor $\Phi \colon \operatorname{rep}(K_c) \to \operatorname{ACM}(X, H)$ is fully faithful, preserving endomorphism algebras. By Atiyah's theorem \cite{At}, $E_V$ is indecomposable if and only if $V \in \operatorname{rep}(K_c)$ is indecomposable.

(2) Write $L_0 := M_1 \otimes P_0$, $L_j := M_2 \otimes P_j$, $Q := \bigoplus_{j=1}^{r-1} L_j$, and $d := \deg_H(L_0)$, so $\deg_H(L_j) = d + \delta$ and $\mu_H(E) = d + \frac{\delta(r-1)}{r}$. Let $F \subset E$ be a proper saturated subsheaf of rank $k$ ($1 \le k \le r-1$). Set $K := F \cap L_0 \subset L_0$ and $I := \operatorname{im}(F \to Q) \subset Q$, giving $0 \to K \to F \to I \to 0$.
\begin{itemize}
    \item If $\operatorname{rk}(K) = 1$, then $\deg_H(K) \le d$ and, since $Q$ is $\mu_H$-semistable of slope $d+\delta$, $\deg_H(I) \le (d+\delta)(k-1)$. Hence $\mu_H(F) \le d + \frac{\delta(k-1)}{k} < d + \frac{\delta(r-1)}{r} = \mu_H(E)$.
    \item If $\operatorname{rk}(K) = 0$, then $F \cong I \subseteq Q$ has rank $k$ and $\deg_H(F) \le (d+\delta)k$. If equality held, the saturation $\widetilde{F}$ of $F$ in $Q$ would be reflexive and would also have degree $(d+\delta)k$; outside a closed subset of codimension $\ge 2$, $\widetilde{F}$ would be a subbundle of the polystable bundle $Q = \bigoplus_{j=1}^{r-1} L_j$ (whose summands are pairwise non-isomorphic) of the same slope $d+\delta$. By the Jordan--H\"older filtration and reflexivity, $\widetilde{F} \cong \bigoplus_{j \in J} L_j$ for some non-empty $J \subset \{1, \dots, r-1\}$. Since $F \subset \widetilde{F}$ has the same degree and rank, $F = \widetilde{F}$, so for any $j_0 \in J$ the inclusion $L_{j_0} \hookrightarrow F \hookrightarrow E$ would split the pullback of \eqref{eq:gen-stable-ext} along $L_{j_0} \hookrightarrow Q$, contradicting $e_{j_0} \neq 0$. 
    
    Therefore, $\deg_H(F)$ must be strictly less than $(d+\delta)k$. Since $\delta$ is the minimum positive degree jump, $\deg_H(F) \le (d+\delta)k - \delta$. Dividing by $k$ yields
    \[
        \mu_H(F) \le d + \delta - \frac{\delta}{k} = d + \frac{\delta(k-1)}{k} < d + \frac{\delta(r-1)}{r} = \mu_H(E).
    \]
\end{itemize}
Hence $E$ is $\mu_H$-stable.
\end{proof}

\begin{remark}\label{rem:comparison}
By definition, any strongly ACM-admissible line bundle $L$ satisfies $H^i(X, L \otimes \alpha) = 0$ for all $i > 0$ and $\alpha \in \operatorname{Pic}^0(X)$, i.e., $L$ is IT-0 (hence $M$-regular). Since IT-0 is closed under extensions, every Kronecker quiver bundle $E$ constructed in Theorem~\ref{thm:general-extensions} inherits IT-0 by \cite{PP03, PP11}.

To compare $E$ fairly with the $c_1=0$ unipotent bundles $F$ of Theorem~\ref{thm:higher_rank}, we initialize the latter as $F(H)$, which is IT-0  whenever $H - K_X$ is ample. Even on equal footing, three sharp differences remain:
\begin{enumerate}
    \item \emph{Universal vs.\ generic ACM-ness:} Since $H \otimes L^{-1}$ is ample, $E(-H)$ is IT-$n$, so $E \otimes P$ is ACM for every $P \in \operatorname{Pic}^0(X)$. By contrast, $F$ is not IT-$n$, so $F(H) \otimes P$ fails to be ACM along translates of $S^i(X)$ ($0 < i < n$).
    \item \emph{Simplicity and wildness:} For $\operatorname{rk} \ge 2$, $F(H)$ retains nilpotent endomorphisms and is never simple, whereas Schur representations of $K_c$ ($c \ge 3$) yield simple bundles $E$ in wild families.
    \item \emph{Slope:} While $F(H)$ saturates the polarization with $\mu_H(F(H)) = H^n$, our quiver bundles achieve IT-0 and CGG strictly below this threshold: $\mu_H(E) = L \cdot H^{n-1} < H^n$.
\end{enumerate}
Finally, since $K_X$ is pseudo-effective on any MAD variety, any Ulrich bundle for $n \ge 2$ must have slope $\frac{1}{2}(K_X + (n+1)H)\cdot H^{n-1} \ge \frac{n+1}{2}H^n > H^n$; hence neither $F(H)$ nor $E$ can ever be Ulrich.
\end{remark}

\subsection{The support locus \texorpdfstring{$S^1(X)$}{S¹(X)} and explicit families}

To apply Theorem~\ref{thm:general-extensions} with $M_1 = M$ and $M_2 = M \otimes P$ (where $P \in \operatorname{Pic}^0(X) \setminus \{\mathcal{O}_X\}$), one needs $P \in S^1(X)^{\circ} := \{ P \in \operatorname{Pic}^0(X) \setminus \{\mathcal{O}_X\} : H^1(X, P) \neq 0 \}$. While $S^1(X)^{\circ} = \emptyset$ when $X$ is an abelian variety, the structure of this locus on more general irregular varieties is completely described by the foundational theorems of Beauville, Green--Lazarsfeld, and Simpson \cite{Beau92, GL, Sim}.

Specifically, the general structure theorem for cohomological support loci asserts that $S^1(X)$ is always a finite union of translates of abelian subvarieties of $\operatorname{Pic}^0(X)$ by torsion points. Crucially for our construction, Beauville \cite{Beau92} demonstrated that any positive-dimensional component of $S^1(X)$ passing through the origin is geometrically induced by an irrational pencil. That is, such a component exists if and only if there is a surjective morphism with connected fibers $f: X \to C$ onto a smooth curve $C$ of genus $g(C) \ge 2$.

When such a fibration exists, the pull-back map $f^*: \operatorname{Pic}^0(C) \hookrightarrow \operatorname{Pic}^0(X)$ embeds the $g(C)$-dimensional Jacobian of the curve directly into $S^1(X)$. By the Leray spectral sequence, for any generic $\beta \in \operatorname{Pic}^0(C) \setminus \{\mathcal{O}_C\}$, setting $P = f^*\beta$ yields an injection $H^1(C, \beta) \hookrightarrow H^1(X, P)$. Since $h^1(C, \beta) = g(C) - 1$ by Riemann-Roch on the curve, the existence of a fibration over a curve of genus $g(C) \ge 4$ automatically guarantees $h^1(X, P) \ge 3$. This is precisely the cohomological threshold required to activate a $c$-Kronecker quiver with $c \ge 3$, which is the engine driving the simple wild representation type of our ACM bundles.

This geometric criterion is remarkably versatile. Several prominent classes of Maximal Albanese Dimension (MAD) varieties naturally admit such fibrations, providing explicit geometric frameworks for our construction beyond trivial product varieties:

\begin{itemize}
    \item \textbf{Surfaces Isogenous to a Higher Product (SIHP):} Let $B_1, B_2$ be smooth curves with $g(B_1) \ge 4$. If one takes unramified \'etale covers $C_i \to B_i$ and a finite group $G$ acting freely on $C_1 \times C_2$ (without mixing the factors), the quotient $X = (C_1 \times C_2)/G$ is a MAD surface. Although $X$ is intrinsically twisted and not globally isomorphic to a product, it retains a smooth fibration $f_1: X \to B_1$. The pull-back $f_1^* \operatorname{Pic}^0(B_1)$ injects an (at least) 4-dimensional abelian subvariety into $S^1(X)$, unconditionally satisfying the quiver bounds.
    
    \item \textbf{Smooth divisors in Product Threefolds:} Let $Y = C_1 \times C_2 \times C_3$ be a product of smooth curves with $g(C_1) \ge 4$, and $g(C_2), g(C_3) \ge 1$. By the Lefschetz hyperplane theorem, a generic smooth ample divisor $X \subset Y$ inherits maximal Albanese dimension. The restriction of the natural projection $Y \to C_1$ provides a surjective morphism $f: X \to C_1$. The pull-back mechanism applies directly, injecting $H^1(C_1, \beta)$ into $H^1(X, P)$ without requiring $X$ to decompose as a product.
    
    \item \textbf{Kodaira Fibered Surfaces:} Let $f: X \to C$ be a Kodaira fibration over a base curve of genus $g(C) \ge 4$ which have maximal Albanese dimension. Such surfaces are of general type, and crucially, their fibrations are strictly non-isotrivial (the smooth fibers vary in moduli). Despite the absence of any global or local product structure, the mere existence of the topological fibration $f$ allows the pull-back mechanism to function seamlessly, guaranteeing the existence of strongly generating quiver components.
\end{itemize}

\begin{example}[Explicit strongly ACM-admissible line bundles and Kronecker wildness]\label{ex:product-surface}
Let $X$ be a product of smooth projective curves of genus at least 1. In general, a line bundle $M$ of multidegree $(d_i)$ is strongly ACM-admissible with respect to a polarization $H$ of multidegree $(h_i)$ if $h_1 > d_1 > 2g(C_1)-2$ for the first factor, and $h_i > d_i > 0$ for all other factors. 

To see the exact mechanics of this numerical bound and how it triggers the quiver representation, consider the surface $X = C \times Y$ where $g(C) = 4$ and $g(Y) = 1$. Let $H = H_C \boxtimes H_Y$ be an ample line bundle of bidegree $(h_1, h_2)$ and $M = M_C \boxtimes M_Y$ a line bundle of bidegree $(d_1, d_2)$.

\textbf{1. Strong ACM-admissibility:} The bundle $M$ is strongly ACM-admissible with respect to $H$ if and only if both $M \otimes \omega_X^{-1}$ and $M^{-1} \otimes H$ are ample. Since $\omega_X = \omega_C \boxtimes \mathcal{O}_Y$, these twisted bundles have bidegrees $(d_1 - 6, d_2)$ and $(h_1 - d_1, h_2 - d_2)$ respectively. Amplitudine requires all these degrees to be strictly positive on both curves, yielding the exact bounds:
\[
    h_1 > d_1 > 2g(C) - 2 = 6 \quad \text{and} \quad h_2 > d_2 > 0.
\]
Satisfying these inequalities naturally guarantees that $M$ is ACM with respect to $H$.

\textbf{2. Initialization:} Because $M^{-1} \otimes H$ is ample, $H^0(X, M(-H)) = 0$. Using the strict bounds $d_1 \ge 7$ and $d_2 \ge 1$, the K\"unneth formula and the Riemann--Roch theorem on the curves yield the dimension of global sections:
\[
    h^0(X, M) = h^0(C, M_C) h^0(Y, M_Y) = (d_1 - 4 + 1)d_2 = (d_1 - 3)d_2 \ge 4 > 0.
\]
Thus, every such $M$ is strictly an initialized ACM line bundle.

\textbf{3. Explicit Quiver Activation ($c=3$):} We can concretely instantiate these bounds by fixing points $c_0 \in C$ and $y_0 \in Y$. Setting $H = \mathcal{O}_C(9c_0) \boxtimes \mathcal{O}_Y(3y_0)$ of bidegree $(9, 3)$ gives a very ample polarization, and $M = \mathcal{O}_C(7c_0) \boxtimes \mathcal{O}_Y(y_0)$ of bidegree $(7, 1)$ serves as our initialized strongly ACM-admissible bundle.

For any generic topologically trivial line bundle $\beta \in \operatorname{Pic}^0(C) \setminus \{\mathcal{O}_C\}$, setting $P = p_1^*\beta \in \operatorname{Pic}^0(X)$, the pair $(M, M \otimes P)$ satisfies Theorem~\ref{thm:general-extensions}(1). By the K\"unneth formula, the extension space computing the arrows of the quiver has dimension:
\[
    c = \dim_k \operatorname{Ext}^1_X(M \otimes P, M) = h^1(C, \beta^{-1}) \cdot h^0(Y, \mathcal{O}_Y) = 3 \cdot 1 = 3.
\]
This precisely activates the $3$-Kronecker quiver, embedding $\operatorname{rep}(K_3)$ fully faithfully into $\operatorname{ACM}(X, H)$ and demonstrating the wild representation type of the surface.
\end{example}

\begin{example}\label{23}
We illustrate Theorem~\ref{thm:general-extensions}(2) by constructing continuous families of $\mu_H$-stable ACM bundles of every rank $r \ge 2$ on products of curves. Throughout, $C$ is a smooth curve of genus $g(C) = 4$ and $Y, Y_1, Y_2$ are elliptic curves ($g = 1$).
\begin{enumerate}
    \item Let $X = C \times Y$ with polarization $H = (11, 6)$, and set $M_1 = (8, 3)$ and $M_2 = (10, 2)$. Both $M_1$ and $M_2$ are strongly ACM-admissible with respect to $H$, and their $H$-degrees are
    \[
        \deg_H(M_1) = 8 \cdot 6 + 3 \cdot 11 = 81, \qquad \deg_H(M_2) = 10 \cdot 6 + 2 \cdot 11 = 82.
    \]
    Hence $\deg_H(M_2) - \deg_H(M_1) = 1$. Since $\deg_H(L) \in \mathbb{Z}$ for every $L \in \operatorname{Pic}(X)$, the minimum positive degree jump is necessarily $\delta = 1$.

    For any $P_0, P_j \in \operatorname{Pic}^0(X)$, the line bundle $\Delta := M_2^{-1} \otimes M_1 \otimes P_0 \otimes P_j^{-1}$ has bidegree $(-2, 1)$ (note that $\deg_H(\Delta) = -1$). Writing $\Delta = \Delta_C \boxtimes \Delta_Y$, we have $h^0(C, \Delta_C) = 0$ and $h^1(C, \Delta_C) = 5$ by Riemann--Roch, while $h^0(Y, \Delta_Y) = 1$ and $h^1(Y, \Delta_Y) = 0$. By the K\"unneth formula,
    \[
        \dim_k \operatorname{Ext}^1_X(M_2 \otimes P_j, M_1 \otimes P_0) = h^1(X, \Delta) = h^1(C, \Delta_C)\,h^0(Y, \Delta_Y) = 5
    \]
    independently of $P_0, P_j \in \operatorname{Pic}^0(X)$. By Theorem~\ref{thm:general-extensions}(2), every extension \eqref{eq:gen-stable-ext} with pairwise distinct $P_1, \dots, P_{r-1} \in \operatorname{Pic}^0(X)$ and non-zero components $e_j$ yields a $\mu_H$-stable ACM bundle $E$ of rank $r$. Moreover, since $\Delta^{-1}$ has bidegree $(2, -1)$, we also have $\operatorname{Hom}_X(M_1 \otimes P_0, M_2 \otimes P_j) = 0$, so $E$ determines $P_0$, the unordered set $\{P_1, \dots, P_{r-1}\}$, and the classes $[e_j] \in \mathbb{P}\operatorname{Ext}^1_X(M_2 \otimes P_j, M_1 \otimes P_0)$ uniquely. As $q(X) = g(C) + g(Y) = 5$, this produces families of $\mu_H$-stable ACM bundles of dimension
    \[
        5 + (r-1)\cdot 5 + (r-1)\cdot (5-1) = 9r - 4.
    \]
Of these parameters, $q(X)=5$ come from twisting by $\operatorname{Pic}^0(X)$ (Remark~\ref{rem:ext1}).
    \item Let $X = C \times Y_1 \times Y_2$ with polarization $H = (11, 19, 6)$, and set $M_1 = (7, 5, 3)$ and $M_2 = (10, 3, 2)$. Both are strongly ACM-admissible with respect to $H$. Writing $F_i$ for the pullback of a point from the $i$-th factor, we have
    \[
        H^2 = 2\bigl(114\, F_2 F_3 + 66\, F_1 F_3 + 209\, F_1 F_2\bigr),
    \]
    which is divisible by $2$ as a $1$-cycle. Consequently, $\deg_H(L) = L \cdot H^2 \in 2\mathbb{Z}$ for every $L \in \operatorname{Pic}(X)$. Computing the $H$-degrees gives
    \[
        \deg_H(M_1) = 2(7 \cdot 114 + 5 \cdot 66 + 3 \cdot 209) = 3510, \qquad
        \deg_H(M_2) = 2(10 \cdot 114 + 3 \cdot 66 + 2 \cdot 209) = 3512,
    \]
    so $\deg_H(M_2) - \deg_H(M_1) = 2 = \delta$. For any $P_0, P_j \in \operatorname{Pic}^0(X)$, the line bundle $\Delta := M_2^{-1} \otimes M_1 \otimes P_0 \otimes P_j^{-1}$ has multidegree $(-3, 2, 1)$. By Riemann--Roch and the K\"unneth formula,
    \[
        \dim_k \operatorname{Ext}^1_X(M_2 \otimes P_j, M_1 \otimes P_0) = h^1(C, \Delta_C)\,h^0(Y_1, \Delta_{Y_1})\,h^0(Y_2, \Delta_{Y_2}) = 6 \cdot 2 \cdot 1 = 12,
    \]
    independently of $P_0, P_j$. Theorem~\ref{thm:general-extensions}(2) therefore yields $\mu_H$-stable ACM bundles of every rank $r \ge 2$ on the threefold $X$. Since $\operatorname{Hom}_X(M_1 \otimes P_0, M_2 \otimes P_j) = 0$ and $q(X) = 6$, the same moduli count gives families of dimension
\[
    6 + (r-1)\cdot 6 + (r-1)\cdot 11 = 17r - 11.
\]
     
\end{enumerate}
\end{example}

\begin{example}[Wild and strictly $\mu_H$-stable ACM bundles on a SIHP]\label{ex:sihp_acm}
The core mechanism driving Theorem~\ref{thm:general-extensions} applies seamlessly beyond global products, for instance on a \emph{Surface Isogenous to a Higher Product (SIHP)}.

Let $B_1$ and $B_2$ be smooth projective curves with $g(B_1) = 4$ and $g(B_2) = 2$, and consider unramified double covers $C_i \to B_i$, so that $g(C_1) = 7$ and $g(C_2) = 3$. The group $G = \mathbb{Z}/2\mathbb{Z}$ acts freely and diagonally on $C_1 \times C_2$. The quotient $X = (C_1 \times C_2)/G$ is an irregular smooth projective surface that is not globally a product, yet admits a smooth isotrivial fibration $f_1 \colon X \to B_1$ with fibers isomorphic to $C_2$ (and similarly $f_2 \colon X \to B_2$ with fibers isomorphic to $C_1$).

Since $G$ acts diagonally, $H^0(X, \Omega_X^1) \cong H^0(B_1, \Omega_{B_1}^1) \oplus H^0(B_2, \Omega_{B_2}^1)$, giving $q(X) = 6$. The induced map $\pi = (f_1, f_2) \colon X \to B_1 \times B_2$ is a finite \'etale cover of degree $2$; hence the Albanese map factors through $\pi$, confirming that $X$ is of Maximal Albanese Dimension. Moreover, because $\pi$ is \'etale, the canonical bundle is $\omega_X \cong \pi^*(\omega_{B_1} \boxtimes \omega_{B_2})$, which has base bidegree $(2g(B_1)-2, \, 2g(B_2)-2) = (6, 2)$ on $B_1 \times B_2$. Since $\pi$ is finite, a pullback $\pi^*(A_1 \boxtimes A_2)$ is ample on $X$ if and only if $\deg(A_1) > 0$ and $\deg(A_2) > 0$. Fix points $b_1 \in B_1$ and $b_2 \in B_2$. We can now activate both parts of Theorem~\ref{thm:general-extensions}:
\begin{enumerate}
    \item \emph{Kronecker wildness (minimal data):} Set
    \[
        M_1 = \pi^*\big(\mathcal{O}_{B_1}(7b_1) \boxtimes \mathcal{O}_{B_2}(3b_2)\big)
        \quad \text{and} \quad
        H = \pi^*\big(\mathcal{O}_{B_1}(8b_1) \boxtimes \mathcal{O}_{B_2}(4b_2)\big).
    \]
    Then both $M_1 \otimes \omega_X^{-1}$ and $H \otimes M_1^{-1}$ have base bidegree $(1, 1)$ and are therefore ample, so $M_1$ is initialized and strongly ACM-admissible with respect to $H$. For any $\beta \in \operatorname{Pic}^0(B_1) \setminus \{\mathcal{O}_{B_1}\}$, set $P = f_1^*\beta \in \operatorname{Pic}^0(X)$. Since $f_1$ has connected fibers ($f_{1*}\mathcal{O}_X \cong \mathcal{O}_{B_1}$), the Leray spectral sequence yields an injection
    \[
        H^1(B_1, \beta^{-1}) \hookrightarrow H^1(X, P^{-1}) \cong \operatorname{Ext}^1_X(M_1 \otimes P, M_1).
    \]
    Because $\beta \neq \mathcal{O}_{B_1}$ has degree $0$, $h^0(B_1, \beta^{-1}) = 0$, and Riemann--Roch gives
    \[
        c = \dim_k \operatorname{Ext}^1_X(M_1 \otimes P, M_1) \ge h^1(B_1, \beta^{-1}) = g(B_1) - 1 = 3.
    \]
    Hence the pair $(M_1, M_1 \otimes P)$ satisfies Theorem~\ref{thm:general-extensions}(1), embedding $\operatorname{rep}(K_3)$ fully faithfully into $\operatorname{ACM}(X, H)$.

    \item \emph{Strict $\mu_{H'}$-stability (minimal slope jump):} Assume further that $\operatorname{Hom}(J(C_1), J(C_2)) = 0$ (which holds for very general $B_1, B_2$). Then $\operatorname{Pic}(C_1 \times C_2) \cong \operatorname{Pic}(C_1) \times \operatorname{Pic}(C_2)$, and since $G = \mathbb{Z}/2\mathbb{Z}$ acts freely on each $C_i$ with $H^2(G, \mathbb{C}^*) = 0$, every $G$-invariant line bundle on $C_i$ descends to $B_i$ and thus has even degree. It follows that for any polarization $H' = \pi^*\big(\mathcal{O}_{B_1}(d_1 b_1) \boxtimes \mathcal{O}_{B_2}(d_2 b_2)\big)$ with $\gcd(d_1, d_2) = 1$, every $L \in \operatorname{Pic}(X)$ satisfies $L \cdot H' \in 2\mathbb{Z}$, so the minimum positive degree jump is $\delta = 2$.

    Set $H' = \pi^*\big(\mathcal{O}_{B_1}(17b_1) \boxtimes \mathcal{O}_{B_2}(7b_2)\big)$ (note $\gcd(17,7) = 1$), and define
    \[
        M_1 = \pi^*\big(\mathcal{O}_{B_1}(7b_1) \boxtimes \mathcal{O}_{B_2}(5b_2)\big), \qquad
        M_2 = \pi^*\big(\mathcal{O}_{B_1}(12b_1) \boxtimes \mathcal{O}_{B_2}(3b_2)\big).
    \]
    Then $M_1 \otimes \omega_X^{-1}$ and $M_2 \otimes \omega_X^{-1}$ have base bidegrees $(1, 3)$ and $(6, 1)$, while $H' \otimes M_1^{-1}$ and $H' \otimes M_2^{-1}$ have base bidegrees $(10, 2)$ and $(5, 4)$; hence both $M_1$ and $M_2$ are strongly ACM-admissible with respect to $H'$. Their $H'$-degrees are
    \[
        \deg_{H'}(M_1) = 2(7 \cdot 7 + 5 \cdot 17) = 268, \qquad
        \deg_{H'}(M_2) = 2(12 \cdot 7 + 3 \cdot 17) = 270,
    \]
    so $\deg_{H'}(M_2) - \deg_{H'}(M_1) = 2 = \delta$.

    Since $q(X) = g(B_1) + g(B_2)$, every $P \in \operatorname{Pic}^0(X)$ is of the form $\pi^*(\beta_1 \boxtimes \beta_2)$ with $\beta_i \in \operatorname{Pic}^0(B_i)$. For any $P_0, P_j \in \operatorname{Pic}^0(X)$, the bundle $\Delta := M_2^{-1} \otimes M_1 \otimes P_0 \otimes P_j^{-1}$ is the pullback via $\pi$ of a line bundle $\Delta_1 \boxtimes \Delta_2$ on $B_1 \times B_2$ of bidegree $(-5, 2)$. Because $\pi$ is finite \'etale, $\mathcal{O}_{B_1 \times B_2}$ is a direct summand of $\pi_*\mathcal{O}_X$, so the projection formula and K\"unneth yield
    \[
        \dim_k \operatorname{Ext}^1_X(M_2 \otimes P_j, M_1 \otimes P_0) = h^1(X, \Delta) \ge h^1(B_1, \Delta_1)\,h^0(B_2, \Delta_2) \ge 8 \cdot 1 = 8
    \]
    by Riemann--Roch on $B_1$ ($g = 4$) and $B_2$ ($g = 2$). Theorem~6.1(2) therefore applies directly, producing continuous families of strictly $\mu_{H'}$-stable ACM bundles of every rank $r \ge 2$ on the SIHP $X$. Moreover, since $\Delta^{-1}$ has base bidegree $(5, -2)$, we have $\operatorname{Hom}_X(M_1 \otimes P_0, M_2 \otimes P_j) = 0$ for all $P_0, P_j \in \operatorname{Pic}^0(X)$, so as in Example~6.4 the resulting families of strictly $\mu_{H'}$-stable ACM bundles of rank $r$ have dimension at least $6r + 7(r - 1) = 13r - 7$.
\end{enumerate}
\end{example}

\begin{remark}[Ulrich wildness]\label{rem:ulrich-wildness}
While the degree-jumping technique of Theorem~\ref{thm:general-extensions} provides strictly $\mu_H$-stable ACM bundles, it cannot be applied directly to Ulrich bundles. Nonetheless, the maximal Albanese dimension setting allows us to deduce that the category of Ulrich bundles is of  wild representation type, provided a strictly stable Ulrich bundle exists (see Casnati \cite{Cas21} for general hypotheses connecting  Ulrich bundles to Ulrich wildness on surfaces and see \cite{Izz} for higher dimensions).

In dimension $n \ge 3$, the existence of low-rank Ulrich bundles remains a difficult open problem in general. However, on product varieties such as $X = C \times Y_1 \times Y_2$, we can construct them explicitly by shifting Ulrich line bundles from the respective curve factors.

Let $X$ be the threefold from Example~\ref{23}(2)  with $g(C) = 4$ and
$g(Y_1) = g(Y_2) = 1$, equipped with the very ample polarization $H = (11,19,6)$,
so that $h_C = 11$, $h_1 = 19$, and $h_2 = 6$. On a smooth curve $B$ of genus $g$
polarized by a line bundle $H_B$ of degree $h$, a line bundle $L_B$ of degree
$h + g - 1$ is Ulrich if and only if $L_B(-H_B) \in \operatorname{Pic}^{g-1}(B) \setminus \Theta_B$.
We can thus choose Ulrich line bundles $L_C, L_1, L_2$ on the three respective
curves of degrees
\[
\deg(L_C) = 11 + 4 - 1 = 14, \qquad
\deg(L_1) = 19 + 1 - 1 = 19, \qquad
\deg(L_2) = 6 + 1 - 1 = 6.
\]
Consider the shifted external tensor product
\[
U = L_C(2H_C) \boxtimes L_1(H_1) \boxtimes L_2.
\]
For $k \in \{1,2,3\}$, the twisted bundle
$U(-kH) = L_C((2-k)H_C) \boxtimes L_1((1-k)H_1) \boxtimes L_2(-kH_2)$ always
contains exactly one factor twisted by $-H_\bullet$. Because $L_C, L_1, L_2$ are
Ulrich on their curves, we have $H^*(C, L_C(-H_C)) = 0$,
$H^*(Y_1, L_1(-H_1)) = 0$, and $H^*(Y_2, L_2(-H_2)) = 0$. The K\"unneth formula
immediately propagates this vanishing to the threefold, yielding
$H^i(X, U(-kH)) = 0$ for all $i$ and all $k = 1,2,3$. Thus, $U$ is an Ulrich
bundle on $X$ with respect to $H$. Furthermore, because $U$ is a line bundle, it
is automatically $\mu_H$-stable.

Once this Ulrich line bundle $U$ is secured, for general choices of
$P_1 \in \operatorname{Pic}^0(X)$ and $\beta \in \operatorname{Pic}^0(C) \setminus \{\mathcal{O}_C\}$
(avoiding the closed translates of the theta divisors), setting
$P_2 = P_1 \otimes p_1^*\beta$ yields Ulrich line bundles $U_1 = U \otimes P_1$
and $U_2 = U \otimes P_2$ of the same slope, with
$\operatorname{End}_X(U_1) \cong \operatorname{End}_X(U_2) \cong k$.
The K\"unneth formula gives
\[
\operatorname{Hom}_X(U_1, U_2) = H^0(X, p_1^*\beta) = 0
\quad\text{and}\quad
\operatorname{Hom}_X(U_2, U_1) = H^0(X, p_1^*\beta^{-1}) = 0,
\]
while
\[
c := \dim_k \operatorname{Ext}^1_X(U_2, U_1)
= h^1(X, p_1^*\beta^{-1}) = h^1(C, \beta^{-1}) = g(C) - 1 = 3.
\]
Thus, $(U_1, U_2)$ is a mutually orthogonal pair of Ulrich line bundles with
extension dimension $c = 3$. By the theory of Kronecker quivers~\cite{King94, FPL, Drozd},
general representations of $K_3$ produce simple Ulrich bundles of every rank
$r \ge 2$ in families whose dimensions grow quadratically (and hence become
arbitrarily large) with $r$, bypassing entirely the rank parity constraints
typical of surface-based constructions~\cite{Lo} (for abelian surfaces, see~\cite{Bo}).
\end{remark}
\section*{Acknowledgements}
The first and second named authors are members of the GNSAGA group of INdAM. The third-named author gratefully acknowledges IISER Berhampur, India for financial support through a Postdoctoral Research Fellowship (PDRF) and for providing a stimulating research environment; he also thanks the Dipartimento di Scienze Matematiche, Politecnico di Torino for their warm hospitality during his visit in November 2026. We thank L. Lombardi and A. Lopez for helpful discussions.
\section*{Declarations}

\textbf{Use of AI tools.} During the preparation of this work, the authors used Gemini Pro solely for language refinement and to assist in checking routine results. After using this tool, the authors reviewed and edited the manuscript and take full responsibility for the final content.

\end{document}